\documentclass[11pt,reqno]{amsart}
\usepackage[T1]{fontenc}
\usepackage{lmodern}
\usepackage{amssymb}
\usepackage[hidelinks]{hyperref}
\calclayout
\hypersetup{pdftitle={Congruences  for two restricted overpartition functions},
  pdfauthor={Jing Jin, Olivia X. M. Yao, and Shi Meng Zhao},
  pdfsubject={Congruences  for two restricted overpartition functions}}

\newtheorem{theorem}{Theorem}[section]
\newtheorem{lemma}[theorem]{Lemma}
\newtheorem{corollary}[theorem]{Corollary}
\numberwithin{equation}{section}
\newcommand{\opone}{\operatorname{op}^{[1]}_{1}}
\newcommand{\optwo}{\operatorname{op}^{[2]}_{1}}
\newcommand{\ped}{\operatorname{ped}}
\newcommand{\Z}{\mathbb{Z}}
\newcommand{\ph}{\varphi}
\newcommand{\arxivref}[1]{\href{https://arxiv.org/abs/#1}{arXiv:#1}}

\title[Congruences  for two restricted overpartition functions]
  {Congruences and residue distributions for two restricted overpartition functions of Banerjee and Bringmann}
\author[Jing Jin, Olivia X.~M. Yao and Shi Meng Zhao]{%
  Jing Jin\textsuperscript{1}, Olivia X.~M. Yao\textsuperscript{2}
  and Shi Meng Zhao\textsuperscript{3}}
\address[1]{College of Agricultural Information,\\
  Jiangsu Agri-animal Husbandry Vocational College,\\
  Taizhou 225300, Jiangsu, P. R. China}
\address[2,3]{School of Mathematical Sciences\\
  Suzhou University of Science and Technology\\
  Suzhou 215009, Jiangsu, P. R. China}
\email{\textsuperscript{1}jinjing19841@126.com,\enspace
  \textsuperscript{2}yaoxiangmei@163.com,\enspace
  \textsuperscript{3}meng\_051413@163.com}

\makeatletter
\renewcommand{\@setauthors}{%
  \begingroup
    \centering\normalfont\normalsize
    \addvspace{\medskipamount}%
    {\large\authors\par}%
    \setlength{\baselineskip}{1.4em}%
    \def\address##1##2{\medskip\textsuperscript{##1}##2\par}%
    \def\email##1##2{\medskip Emails:\enspace ##2\par}%
    \addresses
  \endgroup}
\let\@setaddresses\relax
\makeatother
\date{}

\begin{document}

\begin{abstract}
Recently, Banerjee and Bringmann posed two conjectures on the restricted
overpartition functions $\opone(n)$ and $\optwo(n)$.
El Bachraoui proved the first conjecture. We prove that
$\opone(4n+1)\equiv0\pmod4$ and $\optwo(2n)\equiv\sigma(8n+1)\pmod4$,
where $\sigma$ is the sum of the positive divisors. The latter
congruence implies the second conjecture. We also give asymptotic
estimates for the distribution of residues modulo $8$.
\end{abstract}
\maketitle

\section{Introduction}

The main objective of this paper is to prove some results on congruences
modulo $4$ and the distribution of residues modulo $8$ for the restricted
overpartition functions $\opone(n)$ and $\optwo(n)$ introduced by Banerjee
and Bringmann \cite{BB}. Let us begin with some definitions and background. 
A partition of a
positive integer \(n\) is a nonincreasing sequence of positive integers
with sum \(n\) \cite[Chapter~1]{Andrews}.  An overpartition is a partition in which the
first occurrence of each distinct part may be overlined \cite{CL}.

Recently, Banerjee and Bringmann \cite{BB} related generating functions for
partitions, overpartitions, and two-color partitions to the universal
mock theta functions. In both overpartition families considered here,
even parts are unoverlined and may repeat. Each odd part occurs at most
once overlined and at most once unoverlined.
\begin{enumerate}
\item $\opone(n)$ counts the overpartitions of $n$ whose largest part
is even.
\item $\optwo(n)$ counts the overpartitions of $n$ whose even parts are
congruent to $2$ modulo $4$. If there are $m$ even parts, counted with
multiplicity, every odd part is less than $2m$.
\end{enumerate}
The empty overpartition contributes $\opone(0)=\optwo(0)=1$.

For an indeterminate $z$, the universal mock theta functions of Gordon
and McIntosh \cite{GM} are given in \cite[(1.1)]{BB} by
\[
 g_3(z;q):=\sum_{m\ge0}
   \frac{q^{m(m+1)}}{(z;q)_{m+1}(q/z;q)_{m+1}},\qquad
 g_2(z;q):=\sum_{m\ge0}
   \frac{(-q;q)_m q^{m(m+1)/2}}{(z;q)_{m+1}(q/z;q)_{m+1}}.
\]
Here and throughout this paper, we use the following notation:
\[
(a;q)_0:=1,\qquad (a;q)_n:=\prod_{j=0}^{n-1}(1-aq^j),\qquad
(a;q)_\infty:=\prod_{j\ge0}(1-aq^j).
\]

The generating functions of Banerjee and Bringmann \cite[Theorems~1.2
and~1.5 and their proofs]{BB} specialize at $r=1$ to
\begin{align}
 F_1(q)&:=\sum_{n\ge0}\opone(n)q^n
     =\sum_{m\ge0}\frac{q^{2m}(-q;q^2)_m^2}{(q^2;q^2)_m}
     =\frac{(-q;q^2)_\infty^2}{(q^2;q^2)_\infty}
       g_3(-q;q^2),\label{eq:first-series}\\
 F_2(q)&:=\sum_{n\ge0}\optwo(n)q^n
     =\sum_{m\ge0}\frac{q^{2m}(-q;q^2)_m^2}{(q^4;q^4)_m}
     =\frac{(-q;q^2)_\infty^2}{(q^4;q^4)_\infty}
       g_2(-q;q^2).\label{eq:second-series}
\end{align}

Let $p$ be an odd prime and let $k$ be a nonnegative integer.
Banerjee and Bringmann \cite[Conjecture~4.1]{BB} conjectured that the congruence
\[
\opone(4pn+4k)\equiv 0\pmod{2}
\]
holds for every $n\ge0$ if and only if
$\bigl(\frac{8k+1}{p}\bigr)=-1$, where
$\bigl(\frac{\cdot}{p}\bigr)$ denotes the Legendre symbol. 

El Bachraoui \cite[Theorem~1.2 and Corollary~1.3]{ElB} proved this
conjecture by showing that, for every $n\ge0$,
\[
 \opone(4n)\equiv\ped(n)\equiv
 \begin{cases}
  1,& n=j(j+1)/2\text{ for some integer }j\ge0,\\
  0,& \text{otherwise}
 \end{cases}
 \pmod2,
\]
where $\ped(n)$ counts partitions of $n$ with distinct even parts.

Our first two theorems give congruences modulo $4$ for $\opone(n)$ and
$\optwo(n)$.

\begin{theorem}\label{th:first}
For every $n\ge0$,
\begin{equation}\label{eq:firstmod}
 \opone(4n+1)\equiv0\pmod4.
\end{equation}
\end{theorem}

\begin{theorem}\label{th:second}
For every $n\ge0$,
\begin{equation}\label{eq:even}
 \optwo(2n)\equiv\sigma(8n+1)\pmod4,
\end{equation}
where $\sigma(m):=\sum_{d\mid m}d$ is the sum of the positive divisors of $m$.
\end{theorem}

As an application of Theorem~\ref{th:second}, we prove the following
conjecture of Banerjee and Bringmann \cite{BB}.

\begin{corollary}[Banerjee--Bringmann, Conjecture~4.2]\label{cor:bb}
Let $p$ be an odd prime with $p\not\equiv1\pmod8$. For every $n\ge0$
and $1\le k<p$,
\[
 \optwo\!\left(2p^2n+\frac{p^2-1}{4}+2pk\right)\equiv0\pmod4.
\]
\end{corollary}

For $p\equiv1\pmod8$, Theorem~\ref{th:second} gives the following
criterion.

\begin{corollary}\label{cor:prime-one}
Let $p\equiv1\pmod8$ be prime and let $1\le k<p$. For every $n\ge0$,
\[
 \optwo\!\left(2p^2n+\frac{p^2-1}{4}+2pk\right)
 \equiv
 \begin{cases}
  2 & \text{if }8pn+p+8k\text{ is a square},\\
  0 & \text{otherwise}
 \end{cases}
 \pmod4.
\]
\end{corollary}

All densities below are natural densities in the index $n\ge0$.
The next two theorems concern the residue classes $1,2,3,5,6,7$ modulo $8$.

\begin{theorem}\label{th:second-density}
As $X\to\infty$,
\begin{align*}
 \#\{0\le n\le X:\optwo(2n)\equiv2\text{ or }6\pmod8\}
     &\sim\frac{\pi^2}{4}\frac{X}{\log X},\\
 \#\{0\le n\le X:\optwo(2n)\text{ is odd}\}
     &=\sqrt{2X}+O(1),\\
 \#\{0\le n\le X:\optwo(n)\equiv r\text{ or }r+4\pmod8\}
     &\sim\frac{\sqrt X}{2}\quad (r=1,3).
\end{align*}
In particular,
$\#\{0\le n\le X:\optwo(2n)\not\equiv0\pmod4\}
\sim\pi^2X/(4\log X)$.
\end{theorem}

\begin{theorem}\label{th:first-density}
As $X\to\infty$,
\[
 \#\{0\le n\le X:\opone(4n)\not\equiv0\pmod4\}
     \ll\frac{X}{\sqrt{\log X}}.
\]
\end{theorem}

\begin{corollary}\label{cor:zero-density}
For each $r\in\{1,2,3,5,6,7\}$, the sets
\[
 \{n\ge0:\opone(4n)\equiv r\pmod8\},\qquad
 \{n\ge0:\optwo(2n)\equiv r\pmod8\}
\]
have density zero. The residues $0$ and $4$ together have density one
on each progression. For $r=1,3,5,7$, the set
$\{n\ge0:\optwo(n)\equiv r\pmod8\}$ also has density zero. On all
indices, for $i=1,2$,
\[
 \liminf_{X\to\infty}\frac{1}{X}
 \#\{0\le n\le X:\operatorname{op}^{[i]}_1(n)\equiv0\text{ or }4\pmod8\}
 \ge\frac12.
\]
\end{corollary}

To distinguish the residues $0$ and $4$ for $\optwo(2n)$, define $G(n)\in\{0,1\}$ by
\begin{equation}\label{eq:G}
 \sum_{n\ge0}G(n)q^n:\equiv
 q\psi(q)\psi(q^2)\sum_{j\ge0}\frac{q^j}{1-q^{4j+3}}\pmod2,
\end{equation}
where
\[
 \psi(q):=\sum_{j\ge0}q^{j(j+1)/2}.
\]

\begin{theorem}\label{th:exceptions}
As $X\to\infty$,
\[
 \#\{0\le n\le X:\optwo(2n)\not\equiv4G(n)\pmod8\}
 \sim\frac{\pi^2}{8}\frac{X\log\log X}{\log X}.
\]
\end{theorem}

 This paper is organized as follows. 
Section~\ref{sec:proofs} proves the congruences modulo $4$ and the two
corollaries concerning prime progressions. Section~\ref{sec:density}
proves the density results, using Lemma~\ref{lem:eight} to count the
exceptions to $\optwo(2n)\equiv4G(n)\pmod8$.

\section{Proofs of the congruences}\label{sec:proofs}

Let $\ph(q):=\sum_{j\in\Z}q^{j^2}$. Jacobi's triple product
\cite[Theorem~2.8]{Andrews} is
\begin{equation}\label{eq:triple}
 \sum_{j\in\Z}z^j q^{j(j-1)/2}
 =(q;q)_\infty(-z;q)_\infty(-q/z;q)_\infty.
\end{equation}
By \eqref{eq:triple}, 
\begin{align}
 \ph(-q)&=\frac{(q;q)_\infty^2}{(q^2;q^2)_\infty},&
 \psi(q)&=\frac{(q^2;q^2)_\infty^2}{(q;q)_\infty}.\label{eq:products}
\end{align}

For every integer $k\ge1$, we use the product congruence
\cite[(2.13)]{SY}
\begin{equation}\label{eq:power-product}
 (q;q)_\infty^{2^k}\equiv(q^2;q^2)_\infty^{2^{k-1}}\pmod{2^k}.
\end{equation}
By \eqref{eq:products}, this gives
\begin{equation}\label{eq:phi-power}
 \ph(-q)^{2^{k-1}}
 =\frac{(q;q)_\infty^{2^k}}{(q^2;q^2)_\infty^{2^{k-1}}}
 \equiv1\pmod{2^k}.
\end{equation}
In view of \eqref{eq:products} and \eqref{eq:power-product}, 
\begin{equation}\label{eq:theta-reductions}
 \psi(q)^2\equiv\psi(q^2)\pmod2,\qquad
 \ph(q)\ph(-q)=\ph(-q^2)^2\equiv1\pmod4.
\end{equation}

It follows from  \cite[Ch.~16, Entry~25, p.~40]{BerndtIII}
that 
\begin{subequations}
\begin{align}
 (q;q)_\infty^2
 &=\frac{(q^2;q^2)_\infty(q^8;q^8)_\infty^5}
         {(q^4;q^4)_\infty^2(q^{16};q^{16})_\infty^2}
 -2q\,\frac{(q^2;q^2)_\infty(q^{16};q^{16})_\infty^2}
            {(q^8;q^8)_\infty},\label{eq:dissect-square}\\
 \frac{1}{(q;q)_\infty^2}
 &=\frac{(q^8;q^8)_\infty^5}
         {(q^2;q^2)_\infty^5(q^{16};q^{16})_\infty^2}
 +2q\,\frac{(q^4;q^4)_\infty^2(q^{16};q^{16})_\infty^2}
            {(q^2;q^2)_\infty^5(q^8;q^8)_\infty}.\label{eq:dissect-invsquare}
\end{align}
\end{subequations}
Identity \eqref{eq:dissect-invsquare} can be rewritten as 
\begin{align}
	\psi(q)^2=\ph(q)\psi(q^2)&=\psi(q^2)\ph(q^4) +2q\psi(q^2)\psi(q^8) .\label{eq:theta}
\end{align}

For $m\ge0$, expanding the finite product gives
\begin{align}
 (-q;q^2)_m^2
 &=(-q^2;q^4)_m\prod_{j=1}^{m}
       \left(1+\frac{2q^{2j-1}}{1+q^{4j-2}}\right)\notag\\
 &\equiv(-q^2;q^4)_m
       \left(1+2\sum_{j=1}^{m}\frac{q^{2j-1}}{1+q^{4j-2}}\right)
       \pmod4.\label{eq:finite-even}
\end{align}

The factor $(-q^2;q^4)_m$ is even in $q$, and each fraction in the sum
is odd in $q$. Thus \eqref{eq:first-series} and \eqref{eq:second-series}
give
\begin{equation}\label{eq:odd-parity}
 \opone(2n+1)\equiv\optwo(2n+1)\equiv0\pmod2.
\end{equation}

\begin{proof}[Proof of Theorem~\ref{th:first}]
For $0\le r\le3$, define 
$$
 A_r(q):=\sum_{n\ge0}\opone(4n+r)q^n.$$
Ramanujan introduced $f(q)$ in his last letter to Hardy
\cite[pp.~127--131]{Ramanujan}. Following Watson \cite[p.~62]{Watson},
we use the third-order mock theta functions
\[
 f(q):=\sum_{m\ge0}\frac{q^{m^2}}{(-q;q)_m^2},\qquad
 \omega(q):=\sum_{m\ge0}\frac{q^{2m(m+1)}}{(q;q^2)_{m+1}^2}.
\]

Since $g_3(-q;q^2)=\omega(-q)$ and
$\ph(q)=(q^2;q^2)_\infty(-q;q^2)_\infty^2$ by \eqref{eq:triple},
\eqref{eq:first-series} gives
\[
 (q^2;q^2)_\infty^2 F_1(q)=\ph(q)\omega(-q).
\]
Watson's identity \cite[p.~66]{Watson}, in the form given by Sun and
Yao \cite[(2.4)]{SY}, is
\[
 f(q^8)-2q\omega(-q)-2q^3\omega(-q^4)
 =\frac{(q;q)_\infty^2(q^4;q^4)_\infty^8}
        {(q^2;q^2)_\infty^5(q^8;q^8)_\infty^4}.
\]
Multiplying by $\ph(q)$ and substituting for $\ph(q)\omega(-q)$ gives
\begin{equation}\label{eq:watson}
 \begin{aligned}
  2q(q^2;q^2)_\infty^2 F_1(q)
   &=\ph(q)\bigl(f(q^8)-2q^3\omega(-q^4)\bigr) -\frac{(q^4;q^4)_\infty^6}{(q^8;q^8)_\infty^4}.
 \end{aligned}
\end{equation}

With $q$ replaced by $q^2$, \eqref{eq:dissect-square} gives
\[
 (q^2;q^2)_\infty^2=(q^4;q^4)_\infty
          \bigl(\ph(q^8)-2q^2\psi(q^{16})\bigr).
\]

In \eqref{eq:watson}, substitute $F_1(q)=\sum_{r=0}^3q^r A_r(q^4)$.
Comparing the terms of degrees $2$ and $1$ modulo $4$, respectively,
and using \eqref{eq:theta}, we obtain
\begin{align}
 \ph(q^2)A_1(q)&=2q\psi(q^4)A_3(q),\notag\\
 (q;q)_\infty\bigl(\ph(q^2)A_0(q)-2q\psi(q^4)A_2(q)\bigr)
 &=\psi(q^2)f(q^2).\label{eq:A0-extract}
\end{align}
Since $A_3(q)\equiv0\pmod2$ by \eqref{eq:odd-parity} and $\ph(q^2)$
has constant term $1$, the first identity gives \[A_1(q)\equiv0\pmod4,\]
which yields Theorem  \ref{th:first}. 
\end{proof}

\begin{proof}[Proof of Theorem~\ref{th:second}]
The $q$-binomial theorem \cite[\S1.3]{GR} gives
\[
 \sum_{m\ge0}\frac{(a;q)_m}{(q;q)_m}z^m
 =\frac{(az;q)_\infty}{(z;q)_\infty}.
\]

Extracting the terms of even degree in $q$ from \eqref{eq:second-series}
using \eqref{eq:finite-even} and then replacing $q^2$ by $q$, we apply
the $q$-binomial theorem with base $q^2$, $a=-q$, and $z=q$ to obtain
\begin{align}
 \sum_{n\ge0}\optwo(2n)q^n
 &\equiv\sum_{m\ge0}\frac{(-q;q^2)_m q^m}{(q^2;q^2)_m}
 =\frac{(-q^2;q^2)_\infty}{(q;q^2)_\infty} \nonumber\\
 &=\sum_{n\ge0}\ped(n)q^n
 =\frac{(q^4;q^4)_\infty}{(q;q)_\infty}
 \equiv\psi(q)\ph(q^2)\pmod4,\label{eq:ped}
\end{align}
by the generating function for $\ped(n)$ \cite[(3)]{ElB} and
\eqref{eq:power-product}.
The formula for the number of representations as a sum of 2 triangular
numbers \cite[(18.2.3)]{AB} is
\begin{equation}\label{eq:two-triangular}
 [q^m]\psi(q)^2
 =\sum_{d\mid 4m+1}(-1)^{(d-1)/2}\qquad(m\ge0).
\end{equation}
Here $[q^m]$ denotes the coefficient of $q^m$. Since
$(-1)^{(d-1)/2}\equiv d\pmod4$ for every odd $d$,
\eqref{eq:theta}, \eqref{eq:ped}, and \eqref{eq:two-triangular} give
\begin{align*}
 \optwo(2n)&\equiv[q^n]\bigl(\psi(q)\ph(q^2)\bigr)=[q^{2n}]\psi(q)^2\\
 &=\sum_{d\mid8n+1}(-1)^{(d-1)/2}\equiv\sigma(8n+1)\pmod4. \qedhere
\end{align*}
\end{proof}

\begin{proof}[Proof of Corollaries~\ref{cor:bb} and~\ref{cor:prime-one}]
Set $$N=2p^2n+(p^2-1)/4+2pk, \qquad u=8pn+p+8k.$$ Then
$N$ is even, $4N+1=pu$, $p\nmid u$, and $u\equiv p\pmod8$.
By \eqref{eq:even},
\[
 \optwo(N)\equiv\sigma(pu)=(p+1)\sigma(u)\pmod4.
\]

All divisors of $u$ are odd. Pairing $d$ with $u/d$ gives
\[
 \sigma(u)\equiv
 \begin{cases}1,&   u\text{ is a square},\\0,&\text{otherwise}\end{cases}
 \pmod2.
\]
An odd square is $1$ modulo $8$, so $p\not\equiv1\pmod8$ gives
$2\mid\sigma(u)$. For $p\equiv1\pmod8$, we have $p+1\equiv2\pmod4$.
These give the two corollaries.
\end{proof}

\section{Proofs of the density results}\label{sec:density}

The product in \eqref{eq:ped} also counts partitions with no part
divisible by $4$. For these partitions the divisibility theorem of Gordon
and Ono \cite[Theorem~1]{GO} states that, for every integer $j\ge1$,
\[
 \lim_{X\to\infty}\frac{1}{X}
 \#\{0\le n\le X:\ped(n)\equiv0\pmod{2^j}\}=1.
\]
Taking $j=2$ and using \eqref{eq:ped} gives combined density one
for the residues $0$ and $4$ of $\optwo(2n)$ modulo $8$.

\begin{proof}[Proof of Theorem~\ref{th:second-density}]
Let $M=8n+1$. For an odd prime $p$,
\begin{equation}\label{eq:sigma-prime}
 \sigma(p^e)=\sum_{i=0}^e p^i\equiv
 \begin{cases}
 e+1,&p\equiv1\pmod4,\\
 1,&p\equiv3\pmod4,\ e\text{ even},\\
 0,&p\equiv3\pmod4,\ e\text{ odd}
 \end{cases}\pmod4.
\end{equation}

Since $M\equiv1\pmod{8}$, the multiplicativity of $\sigma$ and the
prime-power formula above show that $\sigma(M)$ is odd if and only if
$M$ is a square. Moreover, $\sigma(M)\equiv2\pmod{4}$ if and only if
\[
M=p^{4j+1}u^2
\]
for some prime $p\equiv1\pmod{8}$ and integers $j\ge0$ and $u\ge1$
with $p\nmid u$.

Set $Y=8X+1$. The prime number theorem in arithmetic progressions
\cite{Davenport} gives
\[
 \pi(y;8,1):=\#\{p\le y:p\text{ prime},\ p\equiv1\pmod8\}
 \sim\frac{y}{4\log y}\qquad(y\to\infty).
\]
The condition $p\mid s$ in $ps^2\le Y$ contributes at most
$\sum_p\lfloor\sqrt{Y/p^3}\rfloor=O(\sqrt Y)$. By \eqref{eq:even},
\begin{align*}
 &\#\{0\le n\le X:\optwo(2n)\equiv2\pmod4\}\\
 &\quad=\sum_{\substack{1\le s\le\sqrt Y\\s\ {\rm odd}}}
      \pi(Y/s^2;8,1)+O(\sqrt Y)\\
 &\quad\sim\frac{Y}{4\log Y}\sum_{\substack{s\ge1\\s\ {\rm odd}}}
      \frac1{s^2}=\frac{\pi^2Y}{32\log Y}
      \sim\frac{\pi^2 X}{4\log X}.
\end{align*}

Indeed, for fixed $T\ge1$ the tail is bounded by
\[
 \sum_{T<s\le\sqrt Y}\pi(Y/s^2;8,1)
 \ll \sum_{T<s\le Y^{1/4}}\frac{Y}{s^2\log Y}
       +\sum_{s>Y^{1/4}}\frac{Y}{s^2}
 \ll\frac{Y}{T\log Y}+Y^{3/4}.
\]
Letting $T\to\infty$ proves the asymptotic. By \eqref{eq:even},
$\optwo(2n)$ is odd precisely when $8n+1$ is a square. Hence
\[
 \#\{0\le n\le X:\optwo(2n)\text{ is odd}\}=
 \left\lfloor\frac{\sqrt{8X+1}+1}{2}\right\rfloor
   =\sqrt{2X}+O(1).
\]

For the full sequence, \eqref{eq:even} and \eqref{eq:odd-parity} give
$\optwo(N)$ odd exactly when $4N+1=s^2$ with $s$ positive and odd.
Then $N$ is even. Let $\Omega_1(s)$ count the prime factors of $s$
congruent to $1$ modulo $4$, with multiplicity. By \eqref{eq:sigma-prime},
\[
 \optwo(N)\equiv\sigma(s^2)\equiv(-1)^{\Omega_1(s)}\pmod4.
\]

Humphries, Shekatkar, and Wong \cite[Proposition~3.5]{HSW} proved
the unconditional estimate
\[
 \sum_{1\le s\le t}(-1)^{\Omega_1(s)}=o(t)\qquad(t\to\infty).
\]

Since $\Omega_1(2s)=\Omega_1(s)$, subtracting the even indices gives,
for $r=1,3$,
\[
 \#\{1\le s\le t:s\ \text{odd},\ \sigma(s^2)\equiv r\pmod4\}
 =\frac{t}{2}-\frac{t}{4}+o(t)=\frac{t}{4}+o(t).
\]
Taking $t=\sqrt{4X+1}$ proves the assertion for $\optwo(N)$.
\end{proof}

\begin{proof}[Proof of Theorem~\ref{th:first-density}]
Using $(-q;q)_m^2\equiv(q;q)_m^2\pmod4$ and the   
identity \cite[p.~21, (2.2.9)]{Andrews}, we obtain
\[
 f(q)\equiv\sum_{m\ge0}\frac{q^{m^2}}{(q;q)_m^2}
       =\frac{1}{(q;q)_\infty}\pmod4.
\]

By \eqref{eq:power-product},
\[
 \frac{\psi(q^2)}{(q^2;q^2)_\infty\ph(q^2)}
 =\frac{(q^4;q^4)_\infty}{\ph(q^2)\ph(-q^2)}
 \equiv(q^4;q^4)_\infty\pmod4 .
\]
Since $2/\ph(q^2)\equiv2\pmod4$, substituting in
\eqref{eq:A0-extract} gives
\begin{equation}\label{eq:zero-series}
 A_0(q)\equiv\frac{(q^4;q^4)_\infty}{(q;q)_\infty}
                 +2q\psi(q^4)A_2(q)\pmod4 .
\end{equation}

El Bachraoui \cite[Lemma~2.1]{ElB} proved that
\[
 F_1(q)\equiv\frac{1}{(q^4;q^4)_\infty}
              \sum_{j\in\Z}q^{6j^2+4j}\pmod2.
\]
Taking $j=2h-1$ extracts the terms of degree $2$ modulo $4$.
By \eqref{eq:triple} with base $q^{12}$ and $z=q^2$,
\begin{align*}
 A_2(q)&\equiv\frac{\sum_{h\in\Z}q^{6h^2-4h}}{(q;q)_\infty}\\
 &=\frac{(q^{12};q^{12})_\infty(-q^2;q^{12})_\infty
              (-q^{10};q^{12})_\infty}{(q;q)_\infty}\\
 &\equiv\frac{(q^2;q^4)_\infty\psi(q^6)}{(q;q)_\infty}
 \equiv\frac{\psi(q^6)}{\psi(q)}\pmod2,
\end{align*}
where the last congruence follows from \eqref{eq:power-product} with
$k=1$, applied at $q$ and $q^2$.
Ramanujan's identity \cite[(2.6)]{Sun},
\[
 \psi(q)\psi(q^3)=\ph(q^6)\psi(q^4)+q\ph(q^2)\psi(q^{12}),
\]
and \eqref{eq:theta-reductions} give
\begin{align*}
 \psi(q^4)A_2(q)
 &\equiv\psi(q)\bigl(\psi(q)\psi(q^3)\bigr)^2\\
 &\equiv\psi(q)\bigl(\psi(q^8)+q^2\psi(q^{24})\bigr)\pmod2 .
\end{align*}

For $d=8,24$, let $R_d(M)$ count the representations
$M=x^2+dy^2$ by positive odd integers $x,y$. For $M=8n+1$,
\[
 [q^n]q^{d/8}\psi(q)\psi(q^d)=R_d(M).
\]
Thus   \eqref{eq:even}, 
\eqref{eq:ped}, and \eqref{eq:zero-series}  give
\[
 \opone(4n)\equiv \sigma(M)+2R_8(M)+2R_{24}(M)\pmod4 .
\]

By Theorem~\ref{th:second-density}, the divisor sum is nonzero
modulo $4$ for $O(X/\log X)$ indices. Since $8y^2=2(2y)^2$ and
$24y^2=6(2y)^2$, it suffices to count the values of $x^2+dy^2$
for $d=2,6$. Bernays's theorem \cite[pp.~91--92]{Bernays}
gives a constant $c_d>0$ such that, as $Y\to\infty$,
\[
 \#\{1\le m\le Y:m=x^2+dy^2\text{ for some }x,y\in\Z\}
 \sim c_d\,\frac{Y}{\sqrt{\log Y}}.
\]
Taking $Y=8X+1$ gives $O(X/\sqrt{\log X})$ indices with
$\opone(4n)\not\equiv0\pmod4$, as required.
\end{proof}

\begin{proof}[Proof of Corollary~\ref{cor:zero-density}]
Theorems~\ref{th:second-density} and~\ref{th:first-density} give
$o(X)$ indices up to $X$ in each of the six residue classes on both
progressions. Theorem~\ref{th:second-density} gives $O(\sqrt X)$ odd
values on the full sequence $\optwo(n)$. Finally,
$\opone(4n+1)\equiv0\text{ or }4\pmod8$ for every $n$ by \eqref{eq:firstmod}.
The indices congruent to $0$ or $1$ modulo $4$ therefore contribute
$X/2+o(X)$ values of $\opone$ in $\{0,4\}$ modulo $8$. For $\optwo$,
the even indices alone contribute $X/2+o(X)$ such values.
\end{proof}

For odd $m\ge1$ and $\Delta\in\{-4,-8\}$, define
\[
 D_\Delta(m):=\sum_{d\mid m}\Bigl(\frac{\Delta}{d}\Bigr),
\]
where
$\bigl(\frac{\Delta}{d}\bigr)$ is the Kronecker symbol. For each positive
integer $m$, define
\[
 b(m):=
 \begin{cases}
  1 & \text{if }m=r^2\text{ for some positive integer }r,\\
  0 & \text{otherwise}.
 \end{cases}
\]

\begin{lemma}\label{lem:eight}
For every $n\ge0$, with $M=8n+1$,
\begin{equation}\label{eq:eight}
 \optwo(2n)-4G(n)\equiv
 3D_{-4}(M)+2D_{-8}(M)+4b(M)\pmod8.
\end{equation}
\end{lemma}

\begin{proof}
We use the following Lambert series expansion for McIntosh's second-order
mock theta function $B(q)$ \cite{McIntosh}. It already appears in
equation~(4.3) of Andrews' 1981 paper \emph{Mordell integrals and
Ramanujan's ``lost'' notebook} and is also recorded by
Chen and Wang \cite[Theorem~3.2, (3.7)]{CW} and Sun and Yao \cite[(2.3)]{SY}.
\[
 B(q):=\sum_{m\ge0}
       \frac{(-q^2;q^2)_m q^{m(m+1)}}{(q;q^2)_{m+1}^2}
 =\frac{(-q^2;q^2)_\infty}{(q^2;q^2)_\infty}
       \sum_{j\in\Z}\frac{(-1)^j q^{2j(j+1)}}{1-q^{2j+1}}.
\]

By \eqref{eq:second-series} and $g_2(-q;q^2)=B(-q)$,
\[
 F_2(q)=\frac{(-q;q^2)_\infty^2}{(q^4;q^4)_\infty}B(-q).
\]
For the product factors in $F_2(q)$ and $B(-q)$, \eqref{eq:products}
gives
\[
 \frac{(-q;q^2)_\infty^2}{(q^4;q^4)_\infty}
 \frac{(-q^2;q^2)_\infty}{(q^2;q^2)_\infty}
 =\frac{(-q;q^2)_\infty^2}{(q^2;q^2)_\infty^2}
 =\frac{1}{\ph(-q)\psi(q^2)}.
\]

Rationalizing the denominator and pairing $j$ with $-j-1$ in the
odd part gives
\begin{align*}
 S(q)&:=\ph(-q)\psi(q^2)F_2(q)
       =\sum_{j\in\Z}\frac{(-1)^j q^{2j(j+1)}}{1+q^{2j+1}}\\
 &=\sum_{j\in\Z}\frac{(-1)^j q^{2j(j+1)}}{1-q^{4j+2}}
   -2q\sum_{j\ge0}\frac{(-1)^j q^{2j(j+2)}}{1-q^{4j+2}} .
\end{align*}

Taking $q^2$ as the base and $c=q$ in \cite[(12.2.9)]{AB}, we obtain
\[
 \sum_{j\in\Z}\frac{(-1)^j q^{j(j+1)}}{1-q^{2j+1}}
 =\frac{(q^2;q^2)_\infty^2}{(q;q^2)_\infty^2}=\psi(q)^2.
\]
It follows that
\begin{equation}\label{eq:S-split}
 S(q)=\psi(q^2)^2-2qC(q^2),\qquad
 C(q):=\sum_{j\ge0}\frac{(-1)^j q^{j(j+2)}}{1-q^{2j+1}}.
\end{equation}

Define $\tau(v):=\sum_{d\mid v}1$. Expanding $C(q)$ modulo $2$ gives
\[
 m=j(j+2)+(2j+1)\ell
 \quad\Longleftrightarrow\quad
 4m+3=(2j+1)(2j+3+4\ell)\qquad(j,\ell\ge0).
\]
Each factorization of $4m+3$ has one factor in each odd class modulo $4$.
Counting first by its smaller factor and then by its factor $3$ modulo
$4$ gives
\begin{equation}\label{eq:C-parity}
 C(q)\equiv\sum_{m\ge0}\frac{\tau(4m+3)}2q^m
      =\sum_{j\ge0}\frac{q^j}{1-q^{4j+3}}\pmod2,
\end{equation}
where the last series counts $4m+3=(4j+3)(4\ell+1)$.

In theta notation, \eqref{eq:dissect-invsquare} gives
\[
 \frac{1}{\ph(-q)}=\frac{(q^2;q^2)_\infty}{(q;q)_\infty^2}
 =\frac{\ph(q^4)+2q\psi(q^8)}{\ph(-q^2)^2}.
\]
Extracting the terms of even degree in $q$ from
$F_2(q)=S(q)/(\ph(-q)\psi(q^2))$ using \eqref{eq:S-split}
and then replacing $q^2$ by $q$, we obtain
\begin{align*}
 \sum_{n\ge0}\optwo(2n)q^n
 &=\frac{\ph(q^2)\psi(q)}{\ph(-q)^2}
       -4q\,\frac{\psi(q^4)C(q)}{\ph(-q)^2\psi(q)}\\
 &\equiv\frac{\ph(q^2)\psi(q)}{\ph(-q)^2}
                   +4\sum_{n\ge0}G(n)q^n\pmod8 .
\end{align*}
Here \eqref{eq:phi-power} and \eqref{eq:theta-reductions} give
$\ph(-q)\equiv1\pmod2$ and $\psi(q^4)/\psi(q)\equiv
\psi(q)\psi(q^2)\pmod2$, so \eqref{eq:C-parity} and \eqref{eq:G}
apply. By   \eqref{eq:power-product},
\begin{align*}
 \frac{\ph(q^2)}{\ph(-q)^2}
 \equiv\ph(q^2)\ph(q)^2\pmod8.
\end{align*}

Since $(\sum_{j\ge1}q^{j^2})^2\equiv\sum_{j\ge1}q^{2j^2}\pmod2$,
\[
 \ph(q^2)\ph(q)^2
 \equiv1+4\sum_{j\ge1}q^{j^2}+6\sum_{j\ge1}q^{2j^2}\pmod8.
\]

For every positive odd integer $m$, the representation formulas of
Jacobi and Dirichlet \cite[p.~260]{Hirschhorn} give
\begin{align*}
 \#\{(x,y)\in\Z^2:x^2+y^2=m\}&=4D_{-4}(m),\\
 \#\{(x,y)\in\Z^2:x^2+2y^2=m\}&=2D_{-8}(m).
\end{align*}

For $m=M=8n+1$, the even coordinate in $x^2+y^2=M$ is divisible
by $4$, and $y$ in $x^2+2y^2=M$ is even. Counting signs and
interchanging coordinates in the first form gives
\begin{align*}
 [q^n]\psi(q)&=b(M),\\
 [q^n]\psi(q)\sum_{j\ge1}q^{j^2}&=\frac{D_{-8}(M)-b(M)}{2},\\
 [q^n]\psi(q)\sum_{j\ge1}q^{2j^2}&=\frac{D_{-4}(M)-b(M)}{2}.
\end{align*}

Consequently,
\begin{align*}
 \optwo(2n)-4G(n)
 &\equiv b(M)+2\bigl(D_{-8}(M)-b(M)\bigr)+3\bigl(D_{-4}(M)-b(M)\bigr)\\
 &\equiv3D_{-4}(M)+2D_{-8}(M)+4b(M)\pmod8 .\qedhere
\end{align*}
\end{proof}

Now, we are ready to prove Theorem~\ref{th:exceptions}. 

\begin{proof}[Proof of Theorem~\ref{th:exceptions}]
Let $Y=8X+1$ and express $M=8n+1$ uniquely as $h s^2$ with $h$
squarefree and $s$ a positive odd integer. For $\Delta=-4,-8$ and an odd prime $p$,
\[
 D_\Delta(p^e)=
 \begin{cases}
   e+1,&\bigl(\frac{\Delta}{p}\bigr)=1,\\
   1,&\bigl(\frac{\Delta}{p}\bigr)=-1,\ e\text{ even},\\
   0,&\bigl(\frac{\Delta}{p}\bigr)=-1,\ e\text{ odd}.
 \end{cases}
\]

By multiplicativity, $2^t\mid D_\Delta(M)$ if $h$ has $t$ prime
factors. For $t\ge3$, \eqref{eq:eight} gives
$$\optwo(2n)\equiv4G(n)\pmod8. $$
 The cases $h=1$ and $h$ prime
contribute $O(\sqrt Y)$ and $O(Y/\log Y)$ integers, respectively,
by the square and prime counts in the proof of Theorem~\ref{th:second-density}.

For $h=p\ell$ with $p<\ell$ prime, $4\mid D_{-8}(M)$ and
$p\ell\equiv1\pmod8$. Thus \eqref{eq:eight} is nonzero on the
right precisely when $p\equiv\ell\equiv a\pmod8$ with $a=1$ or $5$,
and both prime exponents in $M$ are $1$ modulo $4$.
For each such $a$, Meng's theorem
\cite[Theorem~1(i) and Remark~1]{Meng} gives
\[
 P_a(y):=\#\{p\ell\le y:p<\ell\text{ primes},\
                         p\equiv\ell\equiv a\pmod8\}
 \sim\frac{y\log\log y}{16\log y}.
\]

For fixed odd $s$ and $y=Y/s^2$, the prime exponents are both $1$
when $(p\ell,s)=1$. Products with $(p\ell,s)>1$ contribute at most
$$\sum_{r\mid s,\ r\ {\rm prime}}\pi(y/r)=O_s(y/\log y),$$ where
$\pi(v)$ counts the primes up to $v$.

For fixed $T\ge1$, splitting at $Y^{1/4}$ gives
\[
 \sum_{T<s\le\sqrt Y}\bigl(P_1(Y/s^2)+P_5(Y/s^2)\bigr)
 \ll \frac{Y\log\log Y}{T\log Y}+Y^{3/4},
\]
using $P_a(y)\le y$ for $s>Y^{1/4}$. Summing first over odd
$s\le T$ and then letting $T\to\infty$, we obtain
\begin{align*}
 &\#\{0\le n\le X:\optwo(2n)\not\equiv4G(n)\pmod8\}
 \\
 &\quad \sim\frac{2}{16}\frac{Y\log\log Y}{\log Y}
             \sum_{\substack{s\ge1\\s\ {\rm odd}}}\frac1{s^2} 
  =\frac{\pi^2}{64}\frac{Y\log\log Y}{\log Y}
 \sim\frac{\pi^2}{8}\frac{X\log\log X}{\log X}.\qedhere
\end{align*}
\end{proof}

 	\section*{Statements and Declarations}

 \medskip
 \noindent{\bf Competing Interests.}
 The authors declare  no competing interests.

 \noindent{\bf Data availability.}
 No data were generated or analyzed in this study.
 
 \medskip
 \noindent\textbf{Declaration of AI usage.}
 During the development of this work, the authors used generative AI tools to help explore possible proof strategies and to assist with language editing and proofreading. The authors developed and independently verified the mathematical arguments and take  full responsibility for the manuscript’s final content.

\end{document}